\documentclass[12pt,twoside, reqno]{amsart}
\usepackage[pagewise]{lineno}
\usepackage[all]{xy}   
\usepackage {amssymb,latexsym,amsthm,amsmath}
\usepackage[colorlinks, linkcolor=blue, citecolor=red]{hyperref}
\usepackage[utf8]{inputenc}
\usepackage{enumitem} 
\usepackage{tikz}
\usepackage{float}
\usetikzlibrary{arrows.meta}
\usepackage{xcolor}
\usepackage{todonotes}
\usepackage{graphicx}
\usepackage{comment} 

\usepackage{booktabs}

\usepackage{tabularx}

\providecommand{\M}{\mathrm{M}}
\providecommand{\ep}{\varepsilon}

\long\def\symbolfootnote[#1]#2{\begingroup%
\def\thefootnote{\fnsymbol{footnote}}\footnote[#1]{#2}\endgroup}

\newcommand{\Z}{\ensuremath{\mathbb{Z}}}

\newcommand{\R}{\mathbb R}

\def \deg {\mathrm{deg}}

\def \A {\mathcal{A}}

\def \Z {\mathcal{Z}}
\def \ZZ {\mathbb{Z}}

\newtheorem{theorem}{Theorem}[section]
\newtheorem{lemma}[theorem]{Lemma}
\newtheorem{corollary}[theorem]{Corollary}
\newtheorem{proposition}[theorem]{Proposition}
\newtheorem*{theorem*}{Theorem}
\theoremstyle{definition}
\newtheorem{remark}[theorem]{Remark}

\newtheorem{example}[theorem]{Example}

\numberwithin{equation}{section}
\newcommand{\ignore}[1]{}

\newcommand{\mynote}[1]{}

\begin{document}

\setcounter{section}{0}
\setcounter{tocdepth}{1}
\title[Classifying central simple algebras via centralizer types]{Classifying central simple algebras via centralizer types}
\author[Sumit Chandra Mishra]{Sumit Chandra Mishra}
\author[Anupam Singh]{Anupam Singh}
\address{Department of Mathematics, IIT Indore, Khandwa Road, Simrol, Indore, Madhya Pradesh 453552, India}
\email{sumitcmishra@gmail.com}
\address{IISER Pune, Dr. Homi Bhabha Road, Pashan, Pune 411 008, India}
\email{anupamk18@gmail.com}
\thanks{ The first-named author thanks the Department of Science and Technology of India for
the INSPIRE Faculty Fellowship grant IFA23-MA 197 and the Anusandhan National Research Foundation (ANRF) for the ARG-MATRICS Grant (ANRF/ARGM/2025/001651/MTR). The second-named author is funded by an ANRF-MATRICS Grant ANRF/ARGM/2025/000095/MTR}
\today
\begin{abstract}
In finite group theory, the notion of conjugate type, and in Lie algebras, a similar notion of breadth type using centralizers of elements, have been helpful in classification. In this article, we define centralizer type for a central simple algebra using the dimension of the centralizer of its non-central elements. In particular, we compute the centralizer type of small-degree central simple algebras and classify the ones which have centralizer type $(n)$, the centralizer type contains at least one prime, and the centralizer type $(p^{m_1}, \ldots, p^{m_l})$.
\end{abstract}
\maketitle 

\section{Introduction}
Let $k$ be a field with $char(k)\neq 2$. Let $\A$ be a central simple algebra over a field $k$. For a non-zero element $x\in \A$, we denote the centralizer by $C_{\A}(x)=\{y\in \A \mid xy=yx\}$. When $x$ is a central element $C_{\A}(x)=\A$. By the Artin–Wedderburn Theorem, we know that $\A\cong M_r(D)$ for some integer $r\geq 1$ and $D$ a central division algebra. In the article, we wish to explore how far a central simple algebra can be determined by knowing the centralizers. In particular, we prescribe the dimension of centralizers in $\A$ and want to know if this determines the central simple algebra. 

In finite group theory, a group of conjugate type \((n_1, n_2, \dots, n_r)\) is a finite group $G$ whose distinct conjugacy class sizes, equivalently, the indices \([G: C_G(x)]\) of the centralizers of its elements, form the sequence \((n_1, n_2, \dots, n_r)\). This idea has been useful in the classification of $p$-groups (see, for example, ~ \cite{Is99, Is02, Ito70, NYR20}). The similar idea was generalized to Lie algebras, where these are called breadth type (see, for example~\cite{KMS15, KNS23}). Motivated by this, we define the centralizer type of central simple algebras.  Let $n_1, \ldots, n_l$ be a set of positive integers $\geq 2$ with $n_1\leq n_2 \leq \cdots \leq n_l$. A central simple algebra $\A$ is said to be of centralizer type $(n_1, \ldots, n_l)$ if $\{\dim C_{\A}(x)\mid x\in \A\setminus k\} =\{n_1, \ldots, n_l\}$. The question is to determine central simple algebras of a given centralizer type. 

In ~\cite{B15}, Brešar classified the unital algebras in which every non-scalar element \(a\) has the smallest possible centralizer \(C(a)=F[a]\), as well as finite-dimensional algebras over perfect fields in which all such centralizers are commutative. In \cite{FS76}, Fein and Schacher studied central division algebras for which all maximal subfields are Galois and isomorphic.
A closely related line of research asks to what extent a central division algebra is determined by the isomorphism classes of its maximal subfields; we
refer to the survey of Chernousov, Rapinchuk and Rapinchuk~\cite{CRR15} for an account of the main results. Studies regarding classifying algebras which share common structural properties involving certain sub-algebras has been done in \cite{GS10, KM11, Me14, Ch15,  KL22, KMRRS22}.

In Sections \ref{sec:example}, \ref{sec:quaternion} and \ref{sec:degree4}, 
we classify the centralizer type of all central simple algebras of degree $2$, $3$, $4$ and $5$. We classify central simple algebras of type $(p)$ ($p$ prime) in Theorem \ref{thm-type-p}. Furthermore, if the centralizer type has at least one prime then the complete classification is given in Theorem \ref{theorem-centralizer-type-prime}. Next, we classify the centralizer type $(n)$ in Theorem \ref{thm-main-type-n}. Following this, we classify centralizer type $(p^{m_1}, \ldots, p^{m_l})$ in Theorem \ref{thm-multiple-prime-powers} and also show that the consecutive prime powers is attained for crossed product division algebras.


\section{Preliminaries}

We collect some well-known results about central simple algebras and, in particular, central division algebras. We refer to \cite{GS06,B013} for details.

\begin{theorem}\label{DCT}
(Double Centralizer theorem) If $\A$ is a  central simple algebra over a field $k$ and $B\subseteq \A$ is a simple subalgebra, then \(C_{\A}(C_{\A}(B)) = B\), \(C_{\A}(B)\) is simple, and \(\dim_k(\A) = \dim_k(B)\dim_k(C_{\A}(B))\).
    
\end{theorem}

\begin{theorem}\label{thm-contains-separable}
    Let $D$ be a central division algebra of degree $n$. Then $D$ contains a subfield that is a separable extension of $k$ of degree $n$.
\end{theorem}

\begin{theorem}\label{deg-n-subfield-implies-splitting}
    Let $D$ be a central division algebra of degree $n$ over $k$. Then, if $D$ contains a subfield $L$ of degree $n$ over $k$ then $L$ splits $D$. 
\end{theorem}

\begin{theorem}\label{thm-decomposition-div-alg}{\cite[Proposition 4.5.16]{GS06}} 
Let $D$ be a central division algebra over a field $k$, and write
\[
  \deg(D) = p_1^{m_1} \cdots p_r^{m_r}
\]
for the factorization of its index into powers of distinct primes.
Then there exist central division algebras $D_1, \dots, D_r$ over $k$ such that
\[
  D \cong D_1 \otimes_k \cdots \otimes_k D_r
  \qquad \text{and} \qquad
  \deg(D_i) = p_i^{m_i} \quad (i = 1, \dots, r).
\]
Moreover, the $D_i$ are uniquely determined up to isomorphism.

\end{theorem}

\textbf{Notation}: For an algebra $\A$, Let $\Z(\A)$ denote the center of $\A$.

\begin{lemma}\label{same-centralizer-implies-division}
 If $\A$ is a central simple algebra which is not a division algebra, then there exist elements $x,y\in \A\setminus k$ such that $C_{\A}(x) \ncong_k C_{\A}(y).$    
\end{lemma}
\begin{proof}
    Since $\A$ is not a division algebra, by Artin-Wedderburn's theorem, we have $A\cong M_r(D)$, where $r\geq 2$ and $D$ is a central division algebra over $k$.  

    Consider the two elements $x=E_{11}$ and $y=E_{12}$ in $M_r(D)$. By Lemma \ref{centralizer-of-Er} $C_{\A}(x)\cong D\times M_{r-1}(D)$ and thus $\Z(C_{\A}(x))\cong k\times k$. Note that $y\neq 0$, $y^2=0$ and $y\in \Z(C_{\A}(y))$. But there is no such element in $k\times k$. Thus, $C_{\A}(x) \ncong_k C_{\A}(y).$ 
\end{proof}

\begin{lemma}\label{subfields-of-division}
Let $D$ be a central division algebra over $k$ of degree $n$. 
\begin{enumerate}
    \item If $x\in D\setminus k$ then $k[x]$ is a field and $C_{D}(x)$ is a central division algebra over $k[x]$ of dimension $n^2/[k[x]:k]$.

    \item A subfield $L$ is maximal if and only if $C_D(L)=L$. In that case, $[L:k]=n$.

    \item Every subfield is contained in a maximal subfield. 

    \item If $L/k$ is a field extension of degree $n$ then $L$ splits $D$ if and only if $L$ is isomorphic to a subfield of $D$. Such a subfield is maximal.
\end{enumerate}
    
\end{lemma}

\subsection{Centralizers of elements in matrix algebra}

Here we collect some basic results on centralizers of elements in the matrix algebra which will be used later. 
\begin{lemma} \label{centralizer-of-Er}
Let $\A= M_r(D)$ where $\deg D=d$. Consider the element 
\[ \mathcal{E}_m=\begin{pmatrix} I_m&0\\ 0&0 \end{pmatrix},
\qquad 1\leq m<r. \]
Then, $C_\A(\mathcal{E}_m)\cong M_m(D)\times M_{r-m}(D)$. Consequently, $\dim_k C_\A(\mathcal{E}_m) = d^2\big(m^2+(r-m)^2\big)$. 
\end{lemma}
\begin{proof} Write $ X=\begin{pmatrix} P&Q\\ R&S
\end{pmatrix}$. Then, 
\[
\mathcal{E}_mX=\begin{pmatrix}P&Q\\0&0\end{pmatrix},
\qquad
X\mathcal{E}_m=\begin{pmatrix}P&0\\R&0\end{pmatrix}.
\]
Thus, \(\mathcal{E}_mX = X\mathcal{E}_m\) if and only if \(Q = R = 0\). 
\end{proof} 
\noindent We will often use the special case for $r=1$, 
$\dim_k C_A(E_{11})=d^2\big(1+(m-1)^2\big)$.
\begin{lemma}\label{lemma:cent-diag}
Let \(a \in D^\times\) and $ X = diag(a, 0, \ldots, 0)\in M_m(D)$. Then, 
\[C_\A(X)\cong C_D(a)\times M_{m-1}(D). \]
Consequently, $\dim_k C_\A(X) =\dim_k C_D(a)+(m-1)^2d^2$. In particular, if \(a\) generates a maximal subfield of \(D\), then $\dim_k C_\A(X) = d+(m-1)^2d^2$. 
\end{lemma}

Remark: The lemmas above produce two distinct centralizer dimensions whenever \(d>1\) and \(m>1\).

\begin{lemma}\label{cent:nilpotent} Let $J_m= \begin{pmatrix}
0&1&0&\cdots&0\\ 0&0&1&\cdots&0\\ \vdots&&\ddots&\ddots&\vdots\\
0&0&\cdots&0&1\\ 0&0&\cdots&0&0
\end{pmatrix}\in M_m(D)$. Then,
\[ C_{M_m(D)}(J_m)\cong D[t]/(t^m).\] 
Consequently, $\dim_k C_{M_m(D)}(J_m)=md^2$. In particular, when \(D=k\), $\dim_k C_{M_m(k)}(J_m)=m$.
\end{lemma}

\begin{lemma}\label{lemma:centralizer-dimension-split}
Let \(X\in M_n(k)\). Suppose the degrees of its nonconstant invariant factors, arranged in decreasing order, are $d_1\geq d_2\geq\cdots\geq d_r$. Then, $\dim_k C_{M_n(k)}(X) = \sum_{i=1}^{r}(2i-1)d_i$. Equivalently, over an algebraic closure, if \(\lambda_\alpha\) denotes the Jordan partition associated with the eigenvalue \(\alpha\), then
$\dim_k C_{M_n(k)}(X)
= \sum_\alpha\sum_j(\lambda'_{\alpha,j})^2$. 
Here \(\lambda'_\alpha\) denotes the conjugate partition.
\end{lemma}
\begin{proof}
This Lemma is proved in~\cite{ZZ16} when $k=\mathbb C$. Note that for counting dimension we may assume $k$ is algebraically closed. The rest of the proof is similar to the $\mathbb C$ case. 
\end{proof}
\begin{corollary}\label{cor:centralizer-dimension-split}
The set \[
\left\{\sum_i\lambda_i^2 \mid \lambda\vdash n\right\}
\setminus\{n^2\}
\] determines the centralizer type of the split algebra $M_n(k)$. 
\end{corollary}

\begin{theorem}\label{theorem:smallest-dim-centralizer}
Let \(\A\) be a central simple algebra of degree \(n\) over \(k\). Then
\[ \min_{x\in \A} \dim_k C_\A(x) =n = \sqrt{\dim_k \A}. \]
\end{theorem}
\begin{proof}
First we establish the lower bound. Let \(\overline{k}\) be an algebraic closure of \(k\). Since \(\A\) is central simple of degree \(n\), we have $A\otimes_k\overline{k}\simeq M_n(\overline{k})$. For \(x\in A\), consider the linear transformation 
\[ \operatorname{ad}_x : A\rightarrow A, \qquad y\longmapsto xy-yx. \]
We have $C_\A(x) = \ker(\operatorname{ad}_x)$. 
Since extension of scalars preserves the dimension of the kernel, $C_\A(x)\otimes_k\overline{k}
\simeq C_{M_n(\overline{k})}(X)$, where \(X\) is the image of \(x\). Therefore, $\dim_k C_\A(x)
= \dim_{\overline{k}}C_{M_n(\overline{k})}(X)$. Thus, by Lemma~\ref{lemma:centralizer-dimension-split}, we have $\dim_k C_A(x) \geq \sum_{i=1}^{s} n_i =n$. 

Now, we show that the lower bound is attained. By the Artin–Wedderburn theorem, $A\simeq M_r(D)$, where \(D\) is a central division algebra of degree \(d\), with $n=rd$. Choose a separable maximal subfield \(L \subseteq D\). Such a subfield always exists. By the primitive element theorem, we may write $L=k(a)$, $[L:k]=d$. Consider the element
$ x= \begin{pmatrix} a&1&0&\cdots&0\\
0&a&1&\cdots&0\\ 0&0&a&\ddots&\vdots\\ \vdots&\vdots&\ddots&\ddots&1\\ 0&0&\cdots&0&a
\end{pmatrix}  \in M_r(D).$ 
Since \(a\) generates a separable maximal subfield, over \(\overline{k}\) its matrix representation has \(d\) distinct eigenvalues, say, $\lambda_1, \ldots, \lambda_d$. Consequently, over \(\overline{k}\), the element \(x\) is similar to 
\[ J_r(\lambda_1)\oplus J_r(\lambda_2) \oplus \cdots \oplus J_r(\lambda_d).\]
Since these eigenvalues are distinct, its centralizer has dimension $\underbrace{r + r + \cdots+ r}_{d\text{ times}} = rd =n$. Therefore,
$\dim_k C_\A(x) = n$. 
This completes the proof. 
\end{proof}
\section{Examples}\label{sec:example}

\begin{table}[ht]
  \centering
  \renewcommand{\arraystretch}{1.3}
  \begin{tabular}{c p{4.2cm} p{7.0cm}}
    \toprule
    \textbf{Dim.} & \textbf{Centralizer \(C_A(x)\)}
      & \textbf{Necessary and sufficient parameters}\\
    \midrule
    \multicolumn{3}{l}{\emph{Split case: \(A=\mathrm{M}_2(k)\)}}\\
    \midrule
    2 & \(k[t]/(f)\), a quadratic field
      & \(\mu_x=f\) irreducible quadratic (any quadratic field occurs)\\
    2 & \(k\times k\)
      & \(\mu_x=(t-a)(t-b)\) with \(a\neq b\) in \(k\)\\
    2 & \(k[\varepsilon]/(\varepsilon^2)\)
      & \(\mu_x=(t-a)^2\) with \(a\in k\), \(x\neq a\)\\
    4 & \(\mathrm{M}_2(k)\)
      & \(x=a\in k\)\\
    \midrule
    \multicolumn{3}{l}{\emph{Division case: \(A=Q\) a quaternion division algebra}}\\
    \midrule
    2 & \(k[t]/(f)=k(x)\), a maximal subfield of \(Q\)
      & \(\mu_x=f\) irreducible quadratic and \(k[t]/(f)\) splits \(Q\)
        (equivalently, \(k[t]/(f)\) embeds in \(Q\))\\
    4 & \(Q\)
      & \(x=a\in k\)\\
    \bottomrule
  \end{tabular}
  \caption{Element centralizers of a central simple algebra \(A\) of degree \(2\).
           Here \(\mu_x\) is the minimal polynomial of \(x\).}
  \label{tab:centralizers-degree2}
\end{table}

\begin{example}
Let $\A= Q$ be a quaternion algebra over $k$. Then, by Table \ref{tab:centralizers-degree2}, we see that $\A$ is of type $(2)$.  
\end{example}

\begin{example}
    Let $\A$ be a central simple algebra of degree $3$ over $k$. If $\A=M_3(k)$ then the centralizer type is $(3,5)$. If $\A$ is division, then it is of centralizer type $(3)$. See Section \ref{sec:prime}. 
\end{example}

\begin{example}
Let $\A$ be a central simple algebra over $k$ of degree $4$. Then, $\A$ is of type $(4, 8)$ if it is division. If $\A\cong M_2(Q)$ where $Q$ is a quaternion then it has type $(4,6,8)$. Further, if $\A$ is split, then it is of type $(4,6,8,10)$. See Section \ref{sec:degree4} for details. 
\end{example}

\begin{example}
There is no central simple algebra of type $(2,4)$. If $\A$ is central simple algebra of type $(2,4)$ then $\deg\A=2$ by Theorem \ref{theorem:smallest-dim-centralizer}. Now it follows from Table \ref{tab:centralizers-degree2} that there is no such algebra. 
\end{example}

\begin{example}
  Let $\A$ be a central simple algebra of degree $3$ over $k$. If $\A=M_5(k)$ then the centralizer type is $(5,7,9,11,13,17)$. If $\A$ is division, then it is of centralizer type $(5)$. See Section \ref{sec:prime}.  
\end{example}

\section{Classifying Quaternions}\label{sec:quaternion}

\begin{proposition}\label{prop:type-2}
Let $\A$ be a central simple algebra over $k$ of centralizer type $(2)$. Then $\A$ must be a quaternion algebra. Furthermore, all non-trivial centralizers are fields if and only if $\A$ is division.  
\end{proposition}

\begin{proof}
Let $\A$ be a central simple algebra over $k$ such that for all $x\in A\setminus k$, $dim_k{C_\A}(x)=2$. It is enough to prove that $dim_k\A=4$. 

By the Wedderburn's theorem, $\A\simeq M_r(D)$ where $r\geq 1$ and $D$ is a central division algebra over $k$. Let $dim_kD=d^2.$ 

\textbf{Case 1 ($r=1 $)} In this case, $\A=D$ is a central division algebra over $k$ and $d\geq2$. Pick any $x\in D\setminus k$. Then $K=k[x]$ is a field. Using the Double Centralizer theorem, we have $dim_k C_D(x)= dim_k C_D(K)= d^2/m$ where $m=[K:k]$. Note that $m\geq 2$ since $x\notin k$. Also, $K\subseteq C_D(K)$. 
Therefore, $m\leq d^2/m \implies m\leq d$. We have 
$$2=dim_k C_d(X)=d^2/m\geq d, $$
which implies that $d=2$. Thus $dim_k \A=dim_k D=4$.

\textbf{Case 2 ($r\geq 2$)} In this case, we actually show that $\A\simeq M_2(k)$, which is a quaternion algebra. 
Let $e=E_{11} \in M_r(D)$. Then 
by Lemma \ref{centralizer-of-Er}, $dim_k(C_{\A}(e))= d^2\big(1+(r-1)^2\big)$, which equals $2$ by our hypothesis. Hence $d=1$ and $r=2$, i.e., $\A\simeq M_2(k)$.
\end{proof}
\begin{theorem}\label{thm-isom-element-centralizers}
Let \(\A \neq k\) be a central simple algebra over \(k\), and let \(n=\deg(\A)\). The following conditions are equivalent.
\begin{enumerate}
\item For every \(x,y\in A\setminus k\),
   \[
   C_{\A}(x)\cong_k C_{\A}(y).
   \]
\item \(\A\) is a central division algebra satisfying both of the following conditions.
\begin{enumerate}
\item All maximal subfields of \(\A\) are mutually \(k\)-isomorphic.
\item No maximal subfield \(K\) admits a proper intermediate field $k\subsetneq E\subsetneq K$.
\end{enumerate}
\item \(\A\) is a central division algebra possessing, up to \(k\)-isomorphism, a unique splitting field \(K\) of degree \(n\), and \(K/k\) has no proper intermediate fields.

\end{enumerate}
Moreover, whenever these conditions hold, there exists a separable field extension \(K/k\) of degree \(n\) such that $C_A(x)=k[x]\cong_k K$ for every \(x\in A\setminus k\), and every nontrivial element centralizer is a field extension of $k$ of dimension $n$.
\end{theorem}
\begin{proof}
(1)$\implies$(2) 
By Lemma \ref{same-centralizer-implies-division}, we conclude that $\A=D$, a central division algebra over $k$. We show that for all $x,y \in D\setminus k$, $k(x)\cong k(y)$. Let $x\in D\setminus k$. By Lemma \ref{subfields-of-division}, $k(x)$ is the center of $C_D(x)$. Any isomorphism $C_D(x)\cong_k C_D(y)$ restricts to an isomorphism of centers giving an isomorphism $k(x)\cong_kk(y)$ for all $x,y \in D\setminus k$.

Next, we show that for all $x\in D\setminus k$, $k(x)/k$ is a separable field extension of degree $n$. By Theorem \ref{thm-contains-separable}, $D$ has a separable subfield $K_0$ of degree $n$ over $k$. By the Primitive Element Theorem, $K_0=k[x_0]$ for some $x_0\in D\setminus k$. Then by previous paragraph, for every $x\in D\setminus k$, we have $k[x]\cong_k K:=K[x_0]$. Hence $k[x]/k$ is a separable field extension of degree $n$.

Let $L$ be a maximal subfield and pick $y\in L\setminus k$. Then $k[y]\subseteq L.$ By Lemma \ref{subfields-of-division}(2) and previous paragraph, both $k[y]$ and $L$ are field extension of $k$ of degree $n$, thus $L=k[y]\cong_k K$. This proves 2(a). Now, suppose $k\subsetneq E \subsetneq L$ for a maximal subfield $L$. Pick $y\in E\setminus k$. Then we have $n=[k(y):k]\leq [E:k]<[L:k]=n$, a contradiction. This proves 2(b).\\
(2) $\implies $ (1) Let $x \in D \setminus k$. By Lemma \ref{subfields-of-division}(3), $k(x)$ lies in some maximal subfield $L$. Since $k \subsetneq k(x) \subseteq L$, condition (b) forces $k(x) = L$. So $k(x)$ is a maximal subfield. Then by Lemma \ref{subfields-of-division}(2), $C_D(x) = C_D(k(x)) = k(x)$, of degree $n$;
by condition (a), $k(x) \cong_k K$ for one fixed maximal subfield $K$.\\
(2) $\iff$ (3) follows from the fact that the maximal subfields of a central division algebra of degree \(n\) are precisely its degree-\(n\) splitting fields, up to \(k\)-isomorphism.

Assume the conditions hold. The proof of (2) $\implies$(1) shows that for every $x \in A \setminus k$,
$C_A(x) = k(x) = k[x] \cong_k K$,
where $K$ is the common isomorphism type of the maximal subfields. By Theorem \ref{thm-contains-separable}, one maximal subfield is separable, so $K$ is separable. In particular, every nontrivial centralizer is a field of dimension $n$.
\end{proof}

\begin{proposition} 
Let \(Q\) be a quaternion algebra over \(k\). Then all nontrivial centralizers of \(Q\) are mutually \(k\)-isomorphic if and only if
$k$ is formally real and Pythagorean, and 
$Q\cong\left(\frac{-1,-1}{k}\right)$.
In this case, every nontrivial centralizer is isomorphic to
$k(\sqrt{-1})$.
\end{proposition}

\begin{proof}
We already know that \(Q\) must be a division algebra. Note that in characteristic \(2\), a quaternion division algebra contains both separable and purely inseparable quadratic subfields. These cannot be isomorphic. Thus we may assume that \(\operatorname{char}(k)\neq2\).

Write $\displaystyle Q=\left(\frac{a,b}{k}\right)$, with generators satisfying $i^2=a,j^2=b, ij=-ji$. We have $C_Q(i)=k(\sqrt a)$, 
 $C_Q(j)=k(\sqrt b)$, and  $C_Q(ij)=k(\sqrt{-ab}).$
By hypothesis, we have 
$k(\sqrt a)\cong_k k(\sqrt b)
\cong_k k(\sqrt{-ab})$. Two quadratic field extensions \(k(\sqrt u)\) and \(k(\sqrt v)\) are \(k\)-isomorphic precisely when $
u/v\in k^{\times2}.$
Consequently, in the square-class group \(k^\times/k^{\times2}\),
$[a]=[b]=[-ab].$
But $[-ab]=[-1][a][b]=[-1][a]^2=[-1].$
Hence
$[a]=[b]=[-1].$
After rescaling the generators, we obtain
$ Q\cong\left(\frac{-1,-1}{k}\right)$.
Now assume
$
i^2=j^2=-1.$
For arbitrary \(s,t\in k\), not both zero, consider
$x=si+tj$.
Then
$x^2=-(s^2+t^2).$
Therefore, 
$C_Q(x)=k\left(\sqrt{-(s^2+t^2)}\right)$.

By hypothesis,
$k\left(\sqrt{-(s^2+t^2)}\right)
\cong_k k(\sqrt{-1})$.
It follows that
$s^2+t^2\in k^{\times2}.$
Thus \(k\) is Pythagorean. Since \(Q\) is a division algebra, \(-1\) is not a square in \(k\). As every finite sum of squares in a Pythagorean field is a square, \(k\) is formally real.

Conversely, suppose \(k\) is formally real and Pythagorean, and $Q=\left(\frac{-1,-1}{k}\right)$.
Its norm form is
$N(x_0+x_1i+x_2j+x_3ij)
=x_0^2+x_1^2+x_2^2+x_3^2$.
Since $k$ is formally real, this norm form is anisotropic. Hence \(Q\) is a division algebra. For every noncentral element
$x=x_0+x_1i+x_2j+x_3ij$,
we have
$(x-x_0)^2=-(x_1^2+x_2^2+x_3^2)$.
Since \(k\) is Pythagorean, there exists \(c\in k^\times\) such that $x_1^2+x_2^2+x_3^2=c^2$.
Thus$\displaystyle \left(\frac{x-x_0}{c}\right)^2=-1$.
Consequently, $C_Q(x)=k[x]\cong_k k(\sqrt{-1})$.
\end{proof}

We recall a result of Fein-Schaher, which will be used in the next proposition. 

\begin{proposition}\label{Fein-Schacher}{\cite[Corollary 3]{FS76}}
 Let $k$ be a field of characteristic  $\neq 2$. Let D be a central division algebra over $k$. If all maximal subfields of $D$ are Galois over $k$ and are $k$-isomorphic, then
$k$ is Pythagorean and $D$ is the ordinary quaternions over $k$.   
\end{proposition}

\begin{proposition}\label{degree-prime-power}
Let $k, \A, n$ as in Theorem \ref{thm-isom-element-centralizers}. Suppose the equivalent conditions in Theorem \ref{thm-isom-element-centralizers} hold.
Then $\A=D$ is a central division algebra with $\deg(D)=p^m$ for some prime $p$ and positive integer $m$.
Furthermore, if $D$ is a crossed product 
then $D\cong\left(\frac{-1,-1}{k}\right)$
and $k$ is formally real and Pythagorean.
\end{proposition}
\begin{proof} 
Suppose that $\deg(D)=rs$ where $r,s>1$, $\gcd(r,s)=1$.
By Theorem \ref{thm-decomposition-div-alg}, we have $D\cong D_1\otimes_kD_2$,
where $\deg(D_1)=r$, $\deg(D_2)=s$. Choose a maximal subfield $L$ of $D_1$. 
Then $[L:k]=r$. Regarding \(L\) as a subfield of \(D\), choose \(x\in L\setminus k\). We obtain
\[
[k[x]:k]\leq r<rs=\deg(D),
\]
contradicting Theorem \ref{thm-isom-element-centralizers}. 

Now suppose $D$ is a crossed product. Let \(K/k\) be a Galois maximal subfield. Since \(K/k\) has no proper intermediate fields, the fundamental theorem of Galois theory implies $\operatorname{Gal}(K/k)\cong \ZZ/p\ZZ$
for some prime $p$. 
Every maximal subfield of \(D\) is \(k\)-isomorphic to \(K\). By Proposition \ref{Fein-Schacher}, we have that $k$ is Pythagorean, and $D\cong\left(\frac{-1,-1}{k}\right)$. This further implies that $-1$ is not a square in $k.$ Since $k$ is Pythagorean, it also implies that $k$ is formally real. 
\end{proof}

\section{Central simple algebras of degree $4$}\label{sec:degree4}

Let \(A=\M_2(Q)\) act on the right \(Q\)-space \(Q^2\).
Write \(Q[\ep]=Q[t]/(t^2)\) with \(\ep\) central, and put \(R=k[t]\).
For \(x\in A\), Table~\ref{tab:centralizers-M2Q} lists all possibilities for \(C_A(x)\).

\begin{table}[ht]
  \centering
  \renewcommand{\arraystretch}{1.25}
  \begin{tabular}{c l p{8.0cm}}
    \toprule
    \textbf{Dim.} & \textbf{Centralizer} & \textbf{Necessary and sufficient parameters}\\
    \midrule
    4  & \(R/(h)\)              & \(h\) irreducible quartic and \(R/(h)\) splits \(Q\)\\
    4  & \(R/(f^2)\)            & \(f\) irreducible quadratic with \(R/(f)\) embedding in \(Q\)\\
    4  & \(R/(f)\times R/(g)\)  & \(f,g\) distinct monic irreducible quadratics, both fields embedding in \(Q\)\\
    \midrule
    6  & \(Q\times K\)          & \(K\) a quadratic subfield of \(Q\)\\
    \midrule
    8  & \(Q\times Q\)          & two different scalar eigenvalues in \(k\)\\
    8  & \(Q[\ep]\)             & a scalar plus a nonzero square-zero matrix\\
    8  & \(Q\otimes_k F\)       & any quadratic field \(F/k\), including fields that do not embed in \(Q\)\\
    \midrule
    16 & \(\M_2(Q)\)            & a scalar matrix over \(k\)\\
    \bottomrule
  \end{tabular}
  \caption{Centralizers \(C_A(x)\) of elements \(x\in A=\M_2(Q)\), with \(Q\) a quaternion division algebra.}
  \label{tab:centralizers-M2Q}
\end{table}

\begin{table}[ht]
  \centering
  \renewcommand{\arraystretch}{1.3}
  \begin{tabular}{c c p{4.4cm} p{6.0cm}}
    \toprule
    \textbf{Dim.} & \(\boldsymbol{[k(x):k]}\) & \textbf{Centralizer \(C_D(x)\)}
      & \textbf{Necessary and sufficient parameters}\\
    \midrule
    4  & 4 & \(k[t]/(h)\), a maximal subfield of \(D\)
       & \(h\) irreducible quartic and \(k[t]/(h)\) splits \(D\)
         (equivalently, \(k[t]/(h)\) embeds in \(D\))\\
    \midrule
    8  & 2 & \(C_D(F)\), a quaternion division algebra over \(F=k[t]/(f)\),
             with \([C_D(F)]=[D\otimes_k F]\) in \(\operatorname{Br}(F)\)
       & \(f\) irreducible quadratic and \(\operatorname{ind}(D\otimes_k F)=2\)
         (equivalently, \(F\) embeds in \(D\))\\
    \midrule
    16 & 1 & \(D\) & \(x=a\in k\)\\
    \bottomrule
  \end{tabular}
  \caption{Element centralizers of a central division algebra \(D\) of degree \(4\).}
  \label{tab:centralizers-degree4-division}
\end{table}

\begin{proposition}\label{prop:deg-4-types}
Let $\A$ be a degree $4$ central simple algebra. Then,
\begin{enumerate}
\item If $\A$ is the split algebra \(M_4(k)\), then it is of centralizer type \((4,6,8,10)\).
\item If $\A$ is the algebra \(M_2(Q)\), where \(Q\) is a quaternion division algebra, then it is of centralizer type	\((4,6,8)\).
\item If $\A$ is a division algebra \(D\), then it is of centralizer type \((4,8)\).
\end{enumerate}
\end{proposition}

\begin{proof}
(1) This follows from Corollary \ref{cor:centralizer-dimension-split}.\\
(2) This follows from Table ~\ref{tab:centralizers-M2Q}.\\
(3) This follows form Table ~\ref{tab:centralizers-degree4-division}.
    
\end{proof}
Conversely, we have the following. 
\begin{theorem}
Let $\A$ be a central simple algebra over $k$. Then,
\begin{enumerate}
\item $\A$ is of type \((4,6,8,10)\) if and only if $\A$ is a degree $4$ split algebra.
\item $\A$ is of type \((4,6,8)\) if and only if $\A\cong M_2(Q)$ where $Q$ is a quaternion division algebra.
\item $\A$ is of type \((4,8)\) if and only if $\A$ is a central division algebra of degree $4$.
\end{enumerate}
\end{theorem}
\begin{proof}
The proof follows from Theorem \ref{theorem:smallest-dim-centralizer} and Proposition \ref{prop:deg-4-types}.
\end{proof}

\section{Central simple algebras of centralizer type $(p)$ where $p$ is a prime}\label{sec:prime}
Let $p$ be a prime. In this section, we study the centralizer type of a central simple algebra of degree $p$. Note that from the Artin-Wedderburn theorem it follows that such an algebra is either division or split. 
\begin{proposition}\label{prop:degreep}
Let \(\A\) be a central simple algebra of prime degree \(p\). Then the possible dimensions of centralizers of non-central elements in $\A$ is as follows: 
\[
\begin{cases}
\displaystyle
\left\{\sum_{i=1}^{r}\lambda_i^2:
\lambda\vdash p\right\}\setminus\{p^2\},
& \A\cong M_p(k),\\[10pt]
\{p\},& \A\text{ is a division algebra}.
\end{cases}
\]
Here, \(\lambda\vdash p\) denotes an integer partition $p = \lambda_1+\lambda_2+\cdots+\lambda_r,
\qquad \lambda_i\geq1$.
\end{proposition}
\begin{proof}
First we deal with the case of Central division algebras. Let \(D\) be a central division algebra of degree \(p\). For every \(x\in D\setminus k\), the algebra \(k[x]\) is a field (see Lemma~\ref{subfields-of-division}). By the double centralizer theorem, $[k(x):k]\dim_k C_D(x)=p^2$. Since \(k(x)\) is contained in a maximal subfield of degree \(p\), $[k(x):k]\mid p$. As \(p\) is a prime and \(x\notin k\), necessarily $[k(x):k]=p$. Therefore, $\dim_k C_D(x)=p$. Moreover, \(k(x)\subseteq C_D(x)\), and both have dimension \(p\). Hence $C_D(x)=k(x)$. Thus, every noncentral element's centralizer is a maximal subfield.
Consequently, $D$ is of the centralizer type $(p)$. 

When $\A$ is split central simple algebra \(M_p(k)\), this follows from Lemma~\ref{lemma:centralizer-dimension-split} and Corollary~\ref{cor:centralizer-dimension-split}. 
This completes the proof. 
\end{proof}
\noindent Now, we want to see if the division algebras of degree $p$ can be determined by their centralizer type. 

\begin{theorem}\label{thm-type-p}
Let $\A$ be a central simple algebra over $k$. Then $\A$ is of centralizer type $(p)$ if and only if one of the following holds.
\begin{enumerate}
\item $\A$ is a central division algebra of degree $p$.
\item $p=2$ and \(A\simeq M_2(k)\).
\end{enumerate}
\end{theorem}
 \begin{proof}
If $\A$ is a central division algebra of degree $p$, then from Proposition~\ref{prop:degreep} it follows that it is of type $(p)$. In the case $p=2$, it follows from Proposition~\ref{prop:type-2} that it is a quaternion algebra. 

Now, suppose $\A$ is a central simple algebra of type $(p)$. That is, for all $x\in \A\setminus k$, the dimension of $C_{A}(x)$ is $p$. We know $\A\cong M_r(D)$ for some division algebra $D$. When $r=1$, the algebra $\A\cong D$. For $x\in D \setminus k$, we have $k\subset k[x] \subset C_D(x)$. Since $K:=k[x]$ is a field, $C_D(x)$ is also a $K$-vector space. Thus, we have $p=\dim_k C_{D}(x) = [K:k] \dim_K C_D(x)$. Hence, either $[K:k]=p,  \dim_K C_D(x)=1$ or $[K:k]=1, \dim_K C_D(x)=p$. Since $x$ is non-central, the second case can't happen. Hence, $C_D(x)=k[x]$. Now, using the double centralizer theorem, we get $\dim_k D = [K:k] \dim_k C_D(K)$. Since $C_D(K)=C_D(x)=K$, we obtain $\dim_k D = p.p=p^2$. Therefore, $\deg(D)=p$. Now, suppose $r\geq 2$. We will show that necessarily $p=2,  r=2, D=k$.

Let $e=E_{11}= \begin{pmatrix} 1&0\\ 0&0_{r-1} \end{pmatrix}$. Then from Lemma~\ref{centralizer-of-Er}  $C_\A(e) \cong D\times M_{r-1}(D)$ and consequently $\dim_k C_\A(e) = \bigl(1+ (r-1)^2\bigr)\dim_kD$. Whereas, by hypothesis,
\begin{equation}
\bigl(1+(r-1)^2\bigr)\dim_kD=p.
\end{equation}
Since \(r\geq2\), $1+(r-1)^2\geq2$. As \(p\) is prime, the equation above forces $\dim_k D=1$. 
Therefore, $D=k$ and $\A=M_r(k)$. Furthermore, $1+(r-1)^2=p$.

Now, consider the centralizer of a regular nilpotent matrix $N=J_r$. Then by Lemma~\ref{cent:nilpotent}, $C_A(N)=k[N] \cong k[t]/(t^r)$ and hence $\dim_k C_A(N) =r$. Thus, by hypothesis, $r=p$. 

Now, the equation above becomes $1+(p-1)^2=p$. Solving this, we get $p=1, 2$. Thus, since $p$ is prime, we get $p=2$. Consequently, $\A\cong M_2(k)$. This completes the proof.
\end{proof}

Thus, the only central simple algebras of centralizer type $(p)$ are central division algebras of degree $p$ when $p$ is odd; otherwise, when $p=2$, they are quaternion algebras over $k$.

\begin{proposition}
Let \(\A\) be a central simple algebra over \(k\) of type $(n_1, \ldots, n_l)$ where at least one of the $n_i$ is a prime. Suppose $p$ is the smallest prime in $\{n_1, \ldots, n_l\}$. Then the following statements are equivalent.
\begin{enumerate}
\item The minimum dimension of an element centralizer in \(\A\) is \(p\).
\item \(\deg \A =p\).
\item \(\A\) is isomorphic to either \(M_p(k)\) or  a central division algebra \(D\) of degree \(p\).
\end{enumerate}
\end{proposition}
\begin{proof}
{\bf (1) implies (2):} From Theorem~\ref{theorem:smallest-dim-centralizer} it follows that degree of $\A$ is $p$. 

{\bf (2) implies (3):} This is standard, follows from Artin-Wedderburn theorem.

{\bf (3) implies (1):} This follows from Proposition~\ref{prop:degreep}. 
\end{proof}
Further, in the case of a division algebra, any non-central element will have the above property, and in the case of a split algebra we can take a nilpotent (or regular semisimple element) of maximal rank. Consequently, if $\A$ is of centralizer type $(n_1, \ldots, n_l)$ where $n_1=p$ a prime, then 
\[ \A\simeq M_p(k)
\quad\text{or}\quad
A\simeq D,\qquad \dim_kD=p^2. \]
We also note that when $p>2$, $A \simeq M_p(k)$ if and only if $\exists x \in A$ such that $\dim_k C_A(x)=p^2-2p+2$. This is obtained by looking at the element $e=E_{11}$. 

However, if we relax the condition that one of the $n_i$ is prime, then we have the following:
\begin{theorem}\label{theorem-centralizer-type-prime}
Let \(\A\) be a central simple algebra over \(k\) of type $(n_1, \ldots, n_l)$ where at least one of the $n_i$ is a prime, say $p$. Then, $\A$ is one of the following:  
\begin{enumerate}
\item \(\A=D\) is a central division algebra of degree \(p\). In this case, every non-central element has a centralizer of dimension \(p\).
\item $\A = M_n(k)$ 
where there exist positive integers \(a_1, \ldots, a_s\) satisfying \[\begin{aligned} a_1 + \cdots + a_s & =n,\\ a_1^2 + \cdots + a_s^2&=p.
\end{aligned}\]
Moreover, in this case one can always choose \(x\) to be nilpotent.
\end{enumerate}
\end{theorem}
First, we prove a Lemma.
\begin{lemma}
Let \(\A\) be a central simple algebra of degree \( n\) and index \(d\). Then, for every \(x\in \A\), $\operatorname{ind}(\A) \mid \dim_k C_\A(x)$ and $\deg(\A) \leq \dim_k C_\A(x)$.
\end{lemma}
\begin{proof} 
By the Artin–Wedderburn theorem, $\A=M_r(D)$, where \(D\) is a central division algebra over \(k\) of degree \(d\). Therefore, $\dim_k D=d^2$ and $n=rd$.
Let \(F=\overline{k}\). Then $A\otimes_k F\simeq M_n(F)$. Let \(X\in M_n(F)\) be the image of \(x\).
Since the centralizer is the kernel of the linear transformation $\operatorname{ad}_x(y)=xy-yx$, extension of scalars gives 
\[
\dim_k C_A(x)=\dim_F C_{M_n(F)}(X).\]

Let $f_1(t)\mid f_2(t)\mid\cdots\mid f_s(t)$ be the nonconstant invariant factors of \(X\). We claim that
$f_i(t)\in k[t]$ for every \(i\). Indeed, consider the action of \(x\) on the right \(D\)-vector space
$V=D^r$. Viewed as a \(k\)-vector space, $\dim_k V = rd^2 =nd$. After extending scalars to \(F\), $V \otimes_k F \simeq M_{n\times d}(F)$. The action of \(x\) becomes left multiplication by \(X\), which acts independently on each of the \(d\) columns. Thus its matrix is similar to 
\[
\underbrace{X\oplus\cdots\oplus X}_{d\text{ copies}}.
\]
Its invariant factors consist of each \(f_i\) repeated \(d\) times. Since the original transformation was defined over \(k\), its invariant factors belong to \(k[t]\). This proves that $d$ divides the dimension of the centralizer.

The second part is Theorem~\ref{theorem:smallest-dim-centralizer}. 
\end{proof}

\begin{proof}[Proof of the Theorem~\ref{theorem-centralizer-type-prime}:]
Suppose there exists \(x\in A\) such that $\dim_k C_\A(x)=p$. Write $A=M_r(D)$ with $\deg D=d$. By the lemma above, $d\mid p$. Since \(p\) is prime, $d=1$ or $d=p$. 

Suppose \(A\) is nonsplit. Then \(d>1\), so $d=p$. On the other hand, $rd= \deg A \leq p$ (being the smallest possible choice for the centralizer dimension). Therefore, $rp \leq p$, which forces $r=1$. Consequently, $A=D$ and $\deg D=p$. 
Conversely, every central division algebra $D$ is of centralizer type $(p)$. 

Now suppose, $\A$ is split, say, $A=M_n(k)$. From Corollary~\ref{cor:centralizer-dimension-split} we must have \(x\in M_n(k)\) with
\[p=\sum_{\ell=1}^t a_\ell^2,\qquad
n=\sum_{\ell=1}^t a_\ell. \]
Conversely, suppose we have positive integers
\[
a_1\geq a_2\geq\cdots\geq a_t>0
\]
satisfy the above equations. Set \(a_{t+1}=0\), and let \(J_j(0)\) denote the nilpotent Jordan block of size \(j\). Choose 
\[ x=\bigoplus_{j=1}^t J_j(0)^{\oplus(a_j-a_{j+1})}.
\]
Then \(x\in M_n(k)\), and its conjugate Jordan partition is $(a_1,\ldots,a_t)$. Hence $\dim_k C_A(x)
=a_1^2 + \cdots+a_t^2 = p$. This proves the required result. 
\end{proof}
\begin{corollary}
Let $p$ be a prime number. Then no non-split matrix algebra \(M_r(D)\), with \(r>1\) and \(D\neq k\), admits an element with centralizer of dimension $p$.  
\end{corollary}

\section{Central simple algebras of centralizer type $(n)$}
In this section we deal with central simple algebras of which all centralizers have dimension $n$. First, we look at the $n=p^r$ case. 
\begin{proposition}
Let \(\A\) be a finite-dimensional central simple algebra over \(k\). Then the following statements are equivalent.
\begin{enumerate}
\item The minimum dimension of an element centralizer in \(\A\) is \(p^r\). 
\item \(\deg \A=p^r\).
\item There exists an integer \(s\), with \(0\leq s\leq r\), such that  $\A\simeq M_{p^{r-s}}(D_s)$, where \(D_s\) is a central division algebra over \(k\) satisfying $\deg D_s=p^s$. Here we take \(D_0=k\).
\end{enumerate}
Thus, there are exactly \(r+1\) possible structural types, subject to the existence of the corresponding division algebras over \(k\).
\end{proposition}
\begin{proof}
{\bf (1) implies (2):} Follows from Theorem~\ref{theorem:smallest-dim-centralizer}.

{\bf (2) implies (3):} This is simply the Artin-Wedderburn theorem.

{\bf (3) implies (1):} Again, follows from Theorem~\ref{theorem:smallest-dim-centralizer}.
\end{proof}

\begin{lemma}\label{lemma:m2}
For $m\geq 2$, let $\A=M_m(D)$ where $D$ is a central division algebra of degree $d$. Suppose the centralizer of all non-central elements has the same dimension. Then $m=2$, and $D=k$, i.e., $\A=M_2(K)$.
\end{lemma}
\begin{proof}
By taking a regular nilpotent element $X=J_m$ as in Lemma~\ref{cent:nilpotent} we get $\dim_k C_\A(X) = md^2$. Now, consider an idempotent $E_{11} = \operatorname{diag}(1,0,\ldots,0)$ and from Lemma~\ref{lemma:cent-diag} we get $\dim_k C_\A(E_{11})=\bigl(1+(m-1)^2\bigr)d^2$. 
By hypothesis, the two centralizers have equal dimensions. Therefore
\[
md^2=\bigl(1+(m-1)^2\bigr)d^2
\]
which gives $ m=1+(m-1)^2$. Solving this, we get $m=1$ or $m=2$. Since \(m\geq2\), we conclude that the only possibility is $m=2$. 

Thus, we may assume $\A=M_2(D)$ with \(d>1\). Now, choose \(a\in D\setminus k\) and consider $Y= \begin{pmatrix} a&0\\
0&0 \end{pmatrix}$. Since \(a\) is invertible by Lemma~\ref{lemma:cent-diag} we get $\dim_k C_\A(Y)= \dim_k C_D(a) + d^2$. As \(a\) is noncentral, $\dim_k C_D(a) < d^2$. Consequently, $\dim_k C_A(Y)< 2d^2$. On the other hand, $\dim_k C_\A(E) = 2d^2$, contradicting our hypothesis. Thus \(d=1\), and hence
$\A \cong M_2(k)$. 
\end{proof}
\begin{proposition}\label{prop:cent-type-pr}
A central simple algebra $\A$ is of type $(p^r)$, where $p$ is a prime and $r\geq 1$ is an integer, if and only if one of the following possibilities occurs:
\begin{enumerate}
\item \(p=2,\ r=1\), and \(A\cong M_2(k)\).
\item \(A\) is a central division algebra of degree \(p^r\) containing no subfield \(L\) such that $[L:k]=p^s$, $1\leq s<r$. 
\end{enumerate}
\end{proposition}
\begin{proof}
From the Artin–Wedderburn theorem, we can take $\A \cong M_m(D)$, where \(D\) is a central division algebra over \(k\) of degree $d$. Consequently, $\deg \A = md$. We first determine when \(m\geq 2\) is possible. From Lemma~\ref{lemma:m2} we immediately reduce it to $\A \cong M_2(k)$. The remaining details for $M_2(k)$ have been worked out earlier in Section~\ref{sec:example}. This completes the nondivision case.

Now let us assume $m=1$, that is, \(\A = D\) is a central division algebra of degree \(n\). From Lemma~\ref{subfields-of-division} we get that for every \(x\in D\setminus k\), $\dim_k C_D(x)=\frac{n^2}{[k(x):k]}$. Moreover, every maximal subfield of \(D\) has degree \(n\) over \(k\), and \(D\) contains a separable maximal subfield (see Theorem~\ref{thm-contains-separable}). Choose such a maximal subfield \(L\). By the primitive element theorem, we can write $L=k(a)$
for some \(a\in D\setminus k\). Since \([k(a):k]=n\), we obtain $\dim_k C_D(a)=\frac{n^2}{n}=n$. By hypothesis, $\dim_k C_D(a)=p^r$ thus $\deg D = n =p^r$. 

Now for every \(x\in D\setminus k\), $p^r = \frac{p^{2r}}{[k(x):k]}$. Hence, $[k(x):k]=p^r$ and \(k(x)\) is a maximal subfield with $C_D(x)=k(x)$. 
If \(K\) is any subfield satisfying $k\subsetneq K\subseteq D$, choose \(x\in K\setminus k\). Then
\[
k\subsetneq k(x)\subseteq K\subseteq D.
\]
Since \(k(x)\) is already maximal, \(K=k(x)\). Therefore, every subfield properly containing \(k\) is maximal. The converse follows immediately from the Double Centralizer Theorem. This completes the proof.
\end{proof}

\begin{theorem} \label{thm-main-type-n} 
Let $n> 1$ be an integer. A central simple algebra $\A$ is of type $(n)$ if and only if it is one of the following:
\begin{enumerate}
\item $\A=M_2(k)$ and $ n=2$. 
\item \(\A =D\) is a central division algebra satisfying
\begin{enumerate}
\item $\deg D =n$,
\item every subfield $L\subset D$ with $k\subsetneq L$ is a maximal subfield.
\end{enumerate}
Furthermore, in the division case, the integer \(n\) must be a prime power.
\end{enumerate}
\end{theorem}
\begin{proof}
Let $\A\cong M_m(D)$. Suppose $m\geq2$. Since all centralizers of non-central elements are of the same dimension, by Lemma~\ref{lemma:m2}, we get $m=2$ and $\A=M_2(k)$. This case is (1). Thus, we may assume $m=1$ and $\A=D$, a division algebra of degree $n$. 
We need to prove that $n$ is a prime power. This will reduce us to the case of Proposition~\ref{prop:cent-type-pr} and the proof concludes.

Assume that \(n\) has at least two distinct prime divisors. Write $n=p_1^{r_1} p_2^{r_2}\cdots p_t^{r_t}, t\geq2$ where $p_i$ are distinct primes. By the primary decomposition theorem (see Theorem~\ref{thm-decomposition-div-alg}), we get $D\cong D_1\otimes_kD_2\otimes_k\cdots\otimes_kD_t,$ 
where each \(D_i\) is a central division algebra satisfying $\deg D_i=p_i^{r_i}$. Choose a separable maximal subfield \(L=k(a)\) of \(D_1\). Under the natural embedding \(D_1 \hookrightarrow D\), we have
$[k(a):k]=p_1^{r_1}<n$. Consequently, $\dim_k C_D(a)=\frac{n^2}{p_1^{r_1}} > n$. This contradicts the fact that $D$ is of type $(n)$. Therefore, $n=p^r$ for some prime \(p\) and positive integer \(r\). 
\end{proof}

\begin{remark}
In general, not a lot seems to be known about division algebras of degree $p^r$ for $r\geq 2$.  
Indeed, if \(D\) is a crossed product division algebra of centralizer type $(p^r)$, then $r=1$. Since \(D\) is a crossed product, it contains a Galois maximal subfield \(L/k\) with $[L:k]=p^r$. If \(r>1\), the Galois group $G=\operatorname{Gal}(L/k)$
has a subgroup of index \(p\). By Galois correspondence, there exists an intermediate field $
k\subsetneq K\subsetneq L $ with $[K:k]=p$. Choose \(x\in K\setminus k\). Then $[k(x):k]=p$. Consequently, $\dim_k C_D(x) = \frac{p^{2r}}p
=p^{2r-1}$. But $p^{2r-1}>p^r$ whenever \(r>1\), a contradiction. In particular, this applies to every cyclic division algebra.
\end{remark}

\begin{example} 
Suppose $D\cong D_1\otimes_k D_2$ is a division algebra where \(D_1, D_2\) are central division algebras of degrees \(p^a, p^b\), respectively, with \(a, b\geq1\). Then $D$ is not of type $(p^{a+b})$. 
This follows from the proof of the above theorem. 
\end{example}

\begin{example}
There is no central division algebra \(\A\) of type $(4)$. From Theorem~\ref{theorem:smallest-dim-centralizer} degree of $\A$ is $4$. Indeed, by Albert's theorem, every central division algebra of degree \(4\) is a crossed product. Consequently, every such division algebra is of type $(4,8)$ as discussed in Section~\ref{sec:degree4}.  
\end{example}

\section{central simple algebras of centralizer type $(p^{m_1}, \ldots, p^{m_l})$}

In the last section, we saw that central simple algebras of type $(p^r)$ seem to be rare. However, central simple algebras of centralizer type $(p^{m_1}, \ldots, p^{m_l})$ where $l\geq 2$, seem to be abundant. 

\begin{theorem}\label{thm-multiple-prime-powers}
Let $\A$ be a central simple algebra and $p$ a prime. Then, $\A$ is of centralizer type $(p^{m_1}, \ldots, p^{m_l})$ if and only if one of the following holds:
\begin{enumerate}
\item \(\A \cong M_2(k)\), with \(p=2\).
\item \(\A \) is a central division algebra of degree \(p^r\), for some integer \(r\geq1\).
\end{enumerate}
\end{theorem}
\begin{proof} 
By Theorem~\ref{theorem:smallest-dim-centralizer} $\A$ is of degree $p^{m_1}$. By the Artin–Wedderburn theorem, write $A=M_m(D)$, where \(D\) is a central division algebra over \(k\) of degree \(d\). Thus, both \(m\) and \(d\) are powers of \(p\).

Suppose first that \(m\geq2\). Consider the regular nilpotent Jordan block $J_m$ in $M_m(D)$. From Lemma~\ref{cent:nilpotent} $\dim_k C_A(J_m)=md^2$. By hypothesis, \(md^2\) is a power of \(p\). Consequently, $m=p^a, d=p^b$ for some integers \(a\geq1\) and \(b\geq0\). We claim that $m>2$ is not possible. Consider the idempotent $E=\operatorname{diag}(1,0,\ldots,0)$. Then, $\dim_k C_A(E)=d^2\big((m-1)^2+1\big)$ and our hypothesis implies that 
\[
(m-1)^2+1=p^c
\]
for some positive integer \(c\). But \(m=p^a\), so $(m-1)^2+1\equiv2\pmod p$. Hence, \(p\mid2\). Therefore, $p=2$. Now \(m=2^a\) is even. Thus, \(m-1\) is odd, and
\[
(m-1)^2+1\equiv2\pmod4.
\]
The only power of \(2\) congruent to \(2\pmod4\) is \(2\). Consequently, $(m-1)^2+1=2$. Hence, $m=2$.

Now, let us look at the case $A=M_2(D)$ and $d = 2^b>1$. Choose a separable maximal subfield \(K= k(u) \subset D\). Then $[K:k]=d, C_D(u)=K$. Such a subfield exists over an arbitrary field. Consider
\[ X=\begin{pmatrix} u&0\\ 0&0 \end{pmatrix}.
\]
Then, $\dim_k C_A(X) = d+d^2 =d(d+1) =2^b(2^b+1)$.
Since \(b\geq1\), the integer \(2^b+1\) is odd and greater than one. Thus, \(\dim_k C_\A(X)\) cannot be a power of \(2\), a contradiction. Consequently, $d=1$. We obtain the case (1). 

Now, we can assume $m=1$. Suppose \(A=D\) is a central division algebra of degree \(d=p^{m_1}\). By Lemma~\ref{subfields-of-division} dimension of $C_D(x)$ is of the form $\frac{p^{2m_1}}{[k[x]:k]}$. Since $k[x]$ is contained in a maximal subfield, it has degree a prime power. The converse, in this case, is easy to show.  
\end{proof}
Thus, we can see that necessarily $\deg A=p^{m_1}$ and $m_1 \leq m_i\leq 2m_1-1$. Consequently, $l \leq m_1$. In particular, if \(l \geq2\), then \(\A\) is necessarily a division algebra.

\begin{theorem}
Let \(D\) be a crossed-product central division algebra of degree \(p^r\). Then $D$ is of type $(p^r, p^{r+1}, \ldots, p^{2r-1})$. 
\end{theorem}
\begin{proof}
Since \(D\) is a crossed product, it contains a maximal Galois subfield \(K/k\) satisfying $|\operatorname{Gal}(K/k)|=p^r$. A finite \(p\)-group contains subgroups of every order \(p^i\), where \(0\leq i\leq r\). By Galois correspondence, \(K\) contains intermediate fields of every degree
$p, p^2, \ldots,p^r$. Since these extensions are separable, they are simple. Thus, all centralizer dimensions are $p^{2r-1},p^{2r-2},\ldots,p^r$. No other dimensions are possible.
\end{proof}

\begin{example}
Let \(p\) be any prime and \(r\geq1\). Put \(n=p^r\). Choose a prime \(\ell\equiv1\pmod n\), an integer \(a\) which is a primitive root modulo \(\ell\), and \(F=\mathbb Q(\zeta_n)\). Then the symbol algebra $D=(a,\ell)_{n,\zeta_n}$ is a central division algebra of type $(p^r, p^{r+1}, \ldots, p^{2r-1})$. 

Since \(\ell\equiv1\pmod n\), the prime \(\ell\) splits completely in \(F\). Let \(\alpha\) be a root of \(X^n-a\) over \(\mathbb F_\ell\). Then,
\[
\alpha^\ell
=\alpha(\alpha^n)^{(\ell-1)/n}
=a^{(\ell-1)/n}\alpha.
\]
Since \(a\) is a primitive root modulo \(\ell\), the element $a^{(\ell-1)/n}$ has multiplicative order \(n\). Hence the orbit of \(\alpha\) has length \(n\), proving that \(X^n-a\) is irreducible modulo \(\ell\). Using this one can prove that $D=(a,\ell)_{n,\zeta_n}$ is a division algebra.

Furthermore, the elements $u,\ u^p,\ u^{p^2},\ldots,u^{p^{r-1}}$ have centralizers of dimensions 
\[
\dim_F C_D(u^{p^k})
=n\gcd(n,p^k)=p^{r+k},
\]
for \(0\leq k\leq r-1\).
The Double Centralizer Theorem excludes all other dimensions. Therefore, $D$ is of type $(p^r, p^{r+1}, \ldots, p^{2r-1})$.  Note that Dirichlet's theorem on primes in arithmetic progressions guarantees infinitely many choices of primes \(\ell\equiv1\pmod{p^r}\). Thus this construction provides infinitely many examples for every prime power degree.
\end{example}

\section{Centralizer type of decomposable division algebra}
In this section we briefly explore the centralizer type of $D_1\otimes D_2$ when it is a division algebra.
\begin{proposition}
Let \(D_1\) and \(D_2\) be finite-dimensional central division algebras over the same field \(k\), with $\deg D_1=p^r, \deg D_2=q^s$, where \(p,q\) are distinct primes and \(r, s\geq1\). Put $D = D_1\otimes_k D_2$. Then, the possible centralizer dimensions are $\left\{ p^{2r-i} q^{2s-j} \mid
0\leq i\leq r, 0\leq j\leq s, (i, j)\neq(0,0) \right\}$. Moreover, $p^rq^s,\ p^{2r}q^s,\ p^rq^{2s}$ are always centralizer dimension. Consequently, the number of tuples of this type is at least $3$ and at most $(r+1)(s+1)-1$. 
\end{proposition}
\begin{proof}
Since $\gcd(p^r,q^s)=1$, the tensor product of these two central division algebras is again a division algebra, by the coprime-degree tensor product theorem. In particular, $\deg D=p^rq^s$. Now, since $D$ is division from Lemma~\ref{subfields-of-division} we get that $\dim_k C_D(x)=
\frac{p^{2r}q^{2s}}{[k(x):k]}$. Every subfield of \(D\) is contained in a maximal subfield, and every maximal subfield has degree \(p^rq^s\) over \(k\). Therefore $[k(x):k]\mid p^rq^s$. Consequently, $[k(x):k]=p^iq^j$, where $0\leq i\leq r, 
0\leq j\leq s, i+j>0$. It follows that $\dim_k C_D(x)=p^{2r-i}q^{2s-j}$. 

Now, choose separable maximal subfields $L_1=k(a) \subseteq D_1, L_2=k(b)\subseteq D_2$ where $[L_1:k]=p^r, [L_2:k]=q^s$. Consider \(x= a\otimes1\), we have $C_D(a\otimes1)=C_{D_1}(a)\otimes_kD_2$. Since \(C_{D_1}(a)=L_1\), $C_D(a\otimes1)=L_1\otimes_kD_2$. Thus, $\dim_k C_D(a\otimes1)=p^rq^{2s}$. Consider \(y=1\otimes b\) and similarly, $C_D(1\otimes b)=D_1\otimes_kL_2$. Therefore $\dim_k C_D(1\otimes b)=p^{2r}q^s.$
Finally, consider a generator of a maximal subfield
Since \(L_1\) and \(L_2\) have relatively prime degrees, they are linearly disjoint over \(k\).
Consequently, $L=L_1\otimes_kL_2$ is a field of degree $[L:k]=p^rq^s$. It is a separable maximal subfield of \(D\). By the primitive element theorem, choose \(z\in L\) such that $L=k(z)$. Then, $C_D(z)=L$. Therefore, $\dim_k C_D(z)=p^rq^s$. 
\end{proof}
\begin{corollary}
Suppose \(D_1\) and \(D_2\) are cyclic division algebras. Then, the type of $D_1$ is $(p^r, p^{r+1}, \ldots, p^{2r-1})$ and the type of $D_2$ is $(q^s, q^{s+1}, \ldots, q^{2s-1})$. Moreover, the type of $D_1\otimes_k D_2$ is given by $\{p^aq^b \mid r\leq a\leq2r,\; s\leq b\leq2s\} \setminus\{p^{2r}q^{2s}\}$. 
\end{corollary}


\end{document}

Class 1: sets with mixed parity

Proposition. Every element of $\tau(A)$ has the same parity as $n$. So a set containing both an even and an odd number is never a type.

Proof. Every element has the form $\sum a_i^2$ with $\sum a_i = n$, by (C2). Since $a^2 \equiv a \pmod 2$, we get $\sum a_i^2 \equiv \sum a_i = n \pmod 2$. $\blacksquare$

Examples: $\{4, 5\}$, $\{3, 6\}$, $\{4, 7, 8\}$, $\{9, 10\}$.